\documentclass[12pt]{amsart}
\usepackage{amsmath,amssymb,amsthm}
\usepackage{geometry}
\usepackage[colorlinks=true,linkcolor=blue,citecolor=blue,urlcolor=blue]{hyperref}
\numberwithin{equation}{section}

\theoremstyle{plain}
\newtheorem{theorem}{Theorem}[section]
\newtheorem{proposition}[theorem]{Proposition}
\newtheorem{lemma}[theorem]{Lemma}
\newtheorem{corollary}[theorem]{Corollary}

\theoremstyle{definition}
\newtheorem{definition}[theorem]{Definition}

\theoremstyle{remark}
\newtheorem{remark}[theorem]{Remark}

\newcommand{\kk}{\Bbbk}
\newcommand{\id}{\operatorname{id}}
\newcommand{\Pp}{\mathcal{P}}

\title[Hopf quotients and prime-index towers]{Hopf Quotients of Iterated Hopf Ore Extensions and Prime-Index Towers}

\author{Rongchuan Xiong}
\address{Department of Mathematics, Changzhou University,
	Changzhou 213164, China}
\email{rcxiong@foxmail.com, ORCID: 0000-0002-6863-7580}

\author{Naihong Hu$^*$}
\address{MOE Key Laboratory of MEA and Shanghai Key Laboratory of PMMP,
	School of Mathematical Sciences, East China Normal
	University, Shanghai 200241, China}
\email{nhhu@math.ecnu.edu.cn, ORCID: 0000-0001-8162-8155}

	\thanks{$^*$Corresponding author. This work is supported in part by the Fundamental and
		Interdisciplinary Disciplines Breakthrough Plan of the Ministry
		of Education of China (JYB2025XDXM112), the NNSFC (Grant No. 12401041), and the Science and
		Technology Commission of Shanghai Municipality (22DZ2229014).}

\makeatletter
\@namedef{subjclassname@2020}{\textup{2020} Mathematics Subject Classification}
\makeatother

\begin{document}

\begin{abstract}
	We characterize finite-dimensional primitively generated Hopf
	algebras that arise as Hopf quotients of iterated Hopf Ore
	extensions (IHOEs). Over any field of characteristic $p>0$,
	the restricted enveloping algebra $u(\mathfrak g)$ of a
	finite-dimensional restricted Lie algebra $\mathfrak g$ is
	a Hopf quotient of an IHOE if and only if $\mathfrak g$ has
	a complete flag of ordinary Lie subalgebras. Complete chains
	of Hopf subalgebras of successive index $p$ in $u(\mathfrak g)$
	correspond to complete flags of restricted Lie subalgebras.
	We also show that the class of such Hopf algebras is closed
	under taking Hopf subalgebras and under exact extensions
	whose middle term is primitively generated.
	
	Over an algebraically closed field of characteristic $p>0$,
	for every $m\geq2$ we construct a Hopf algebra epimorphism
	from an IHOE onto a finite-dimensional connected
	cocommutative Hopf algebra $H$ such that the image of the
	penultimate term in the IHOE tower is a maximal proper Hopf
	subalgebra of $H$ of index $p^m$. In odd characteristic,
	$H$ has no Hopf subalgebra of index $p$.
\end{abstract}

\maketitle
\raggedbottom

\section{Introduction}

Brown and Zhang asked which finite-dimensional connected Hopf algebras over an
algebraically closed field of positive characteristic are Hopf quotients of
iterated Hopf Ore extensions (IHOEs) \cite[Question~9.13(a)]{BZ}.
Over a field $\kk$ of characteristic $p>0$, we answer
this question for primitively generated Hopf algebras
and investigate the relation with complete chains of Hopf subalgebras
of successive index $p$.

For an algebra automorphism $\sigma$ of $R$ and a
$\sigma$-derivation $\delta$, the Ore extension
$R[X;\sigma,\delta]$ is defined by
\[
Xa=\sigma(a)X+\delta(a),\qquad \delta(ab)=\sigma(a)\delta(b)+\delta(a)b.
\]
A Hopf Ore extension (abbreviated to HOE) is an Ore extension endowed
with a Hopf algebra structure extending that of $R$.
An $r$-step IHOE over $\kk$ is a connected Hopf algebra with a finite chain of Hopf subalgebras
\begin{equation}\label{eq:ihoe-chain}
	\kk=T_0\subsetneq T_1\subsetneq\cdots\subsetneq T_r=T,
\end{equation}
such that $T_i=T_{i-1}[X_i;\sigma_i,\delta_i]$ for $1\leq i\leq r$.
We allow $r=0$, with $T=\kk$. See e.g. \cite{BZ} for details.

Ore extensions were introduced in \cite{Ore}.
Hopf algebra structures on Ore extensions were
studied in pointed Hopf algebras by Beattie,
D\u{a}sc\u{a}lescu and Gr\"unenfelder \cite{BDG}. HOEs $R[X;\sigma,\delta]$ were defined and studied by Panov
\cite{Panov}. More general definitions are treated in \cite{BOZZ,YWC,Huang}.

Over an algebraically closed field of characteristic zero, the graded Hopf algebra associated to the coradical filtration of a connected Hopf algebra of finite Gelfand--Kirillov dimension is a polynomial algebra \cite{Zhuang}. In characteristic zero, connected graded
Hopf algebras of finite Gelfand--Kirillov dimension
are IHOEs \cite{ZSL}. Related results concern
homogeneous Hopf subalgebras
\cite{LiZhou} and coideal subalgebras
\cite{Zhou}. Hopf subalgebras and
Hopf quotients of IHOEs remain IHOEs in
characteristic zero \cite[Theorems~5.6 and~5.12]{YuZhou}.
Hu and Wu construct a family of connected Hopf algebras with finite Gelfand–Kirillov dimension, none of which is an IHOE of the universal enveloping algebra of its primitive Lie algebra \cite{HuWu}.
Hopf quotients have also been used in the study of rank-one pointed Hopf
algebras \cite{KR,Scherotzke,WYC} and in constructions with explicit PBW bases \cite{JHXZ}.

A Hopf algebra $H$ is \emph{primitively generated}
if it is generated as an algebra by the space of primitive elements $\Pp(H)$.
Every finite-dimensional primitively generated
Hopf algebra over $\kk$ is canonically isomorphic
to the restricted enveloping algebra $u(\Pp(H))$ \cite{MilnorMoore}.

For a restricted Lie algebra $\mathfrak g$, write
\[
u(\mathfrak g)=U(\mathfrak g)/\langle a^p-a^{[p]}:a\in\mathfrak g\rangle,
\]
where $U(\mathfrak g)$ is the ordinary enveloping
algebra and $a\mapsto a^{[p]}$ is the restricted
$p$-operation. If $\mathfrak g$ is
finite-dimensional, then by the restricted PBW theorem, $\dim u(\mathfrak g)=p^{\dim\mathfrak g}$; see \cite{Jacobson,SF}.

Let $\mathfrak g$ be a Lie algebra of dimension $n$. A \emph{complete flag of ordinary Lie subalgebras}
of  $\mathfrak g$ is a chain of Lie subalgebras
\[
0=L_0\subsetneq L_1\subsetneq\cdots\subsetneq L_n=\mathfrak g,
\]
such that $\dim L_i=i$. If $\mathfrak g$ is restricted, the flag is a
\emph{complete restricted flag} if every $L_i$ is also closed under
the $p$-operation.

\begin{theorem}\label{thm:quotients}
	Let $\mathfrak g$ be a finite-dimensional
	restricted Lie algebra over $\kk$.
	Then $u(\mathfrak g)$ is a Hopf quotient of
	an IHOE if and only if $\mathfrak g$ has a
	complete flag of ordinary Lie subalgebras.
\end{theorem}

As a consequence, the class of finite-dimensional primitively
generated Hopf algebras that are Hopf quotients of IHOEs is
closed under taking Hopf subalgebras; see
Corollary~\ref{cor:ihoe-quotient-subalgebras}.

For an exact sequence of finite-dimensional Lie algebras
\[
0\longrightarrow\mathfrak a\longrightarrow\mathfrak g
\longrightarrow\mathfrak q\longrightarrow0,
\]
$U(\mathfrak g)$ is an IHOE if and only if both
$U(\mathfrak a)$ and $U(\mathfrak q)$ are IHOEs.
For an exact sequence of restricted Lie algebras, the
corresponding statement holds for Hopf quotients of IHOEs.
In particular, if
\[
\kk\longrightarrow A\longrightarrow H
\longrightarrow Q\longrightarrow\kk
\]
is an exact sequence of finite-dimensional connected Hopf
algebras and $H$ is primitively generated, then $H$ is a
Hopf quotient of an IHOE if and only if both $A$ and $Q$
are Hopf quotients of IHOEs.

The hypothesis that $H$ is primitively generated is
necessary. In every positive characteristic, there is
an exact sequence of finite-dimensional connected Hopf
algebras whose end terms are restricted enveloping
algebras and Hopf quotients of IHOEs, whereas the middle
term is not a Hopf quotient of any IHOE; see Remark~\ref{rem:extension-counterexample}.

Complete flags of Lie algebras have been studied by
Bowman, Towers and Varea \cite{BTV}, and restricted
flags by P\'aez-Guill\'an, Siciliano and Towers
\cite{PST}. Over an algebraically closed
field of characteristic $p>2$, by Theorem~\ref{thm:quotients}
and \cite{BTV}, $u(\mathfrak g)$ is a
Hopf quotient of an IHOE exactly when every
composition factor of $\mathfrak g$ is one-dimensional,
three-dimensional split simple, or a Zassenhaus algebra.
Over an algebraically closed field of characteristic $p>0$,
Corollary~\ref{cor:sln}
shows that $u(\mathfrak{sl}_n)$ is not a Hopf quotient
of an IHOE for $n\geq3$, which confirms the example
$n=3$ suggested by Brown and Zhang
\cite[discussion following Question~9.13(a)]{BZ}.

We compare Theorem~\ref{thm:quotients} with the
existence of complete chains of Hopf subalgebras of
successive index $p$. Let $H$ be a finite-dimensional
Hopf algebra and $A$ a Hopf subalgebra of $H$.
By the Nichols--Zoeller theorem, $H$ is free as an
$A$-module, and its rank is
$[H:A]=\dim H/\dim A$ \cite{NZ}.
A \emph{complete index-$p$ tower} of $H$ is a chain
of Hopf subalgebras
\begin{equation}\label{eq:intro-tower}
	\kk=B_0\subsetneq B_1\subsetneq\cdots\subsetneq B_s=H,
\end{equation}
such that $[B_i:B_{i-1}]=p$ for every $i$.

By Proposition~\ref{prop:towers}, $u(\mathfrak g)$
has a complete index-$p$ tower if and only if
$\mathfrak g$ has a complete flag of restricted
Lie subalgebras. Thus, for restricted enveloping
algebras, Theorem~\ref{thm:quotients} characterizes
IHOE quotients by complete flags of ordinary Lie subalgebras, whereas
complete index-$p$ towers correspond to restricted
flags.

In a complete flag of Lie algebras, consecutive
terms differ in dimension by one. For Hopf subalgebras
arising as images of an IHOE, the index
between consecutive distinct images need not be $p$.
This raises the question of how large such an index
can be, even when the last Ore generator is primitive.

 Let $\pi:T\twoheadrightarrow H$ be a Hopf algebra epimorphism, where $T$ is an IHOE given by \eqref{eq:ihoe-chain}.
Then $H$ has a chain of Hopf subalgebras
\[
\kk=\pi(T_0)\subseteq\pi(T_1)\subseteq\cdots\subseteq\pi(T_r)=H.
\]
A proper Hopf subalgebra $A$ of $H$ is called
\emph{maximal} if there is no Hopf subalgebra
$B$ with $A\subsetneq B\subsetneq H$.

\begin{theorem}\label{thm:unbounded}
	Suppose $\kk$ is algebraically closed. For any given
	$m\geq2$, there exists a Hopf algebra epimorphism
	$\pi$ from an IHOE $T$ with \eqref{eq:ihoe-chain}
	to a finite-dimensional connected cocommutative
	Hopf algebra $H$ such that
	\begin{enumerate}
		\item $\pi(T_{r-1})$ is a maximal proper
		Hopf subalgebra of $H$ and
		$[H:\pi(T_{r-1})]=p^m$;
		\item the last Ore generator $X_r$ is primitive;
		\item if $p>2$, then $H$ has no Hopf subalgebra of index $p$.
	\end{enumerate}
	One may take $H=u(\mathfrak g_m)$ with $\dim\mathfrak g_m=p^m+m-1$.
\end{theorem}

In the proof of Theorem~\ref{thm:quotients}, we use the restricted PBW
theorem to construct a coalgebra retraction, which allows us to choose
the image of the Ore generator to be primitive. The Ore relation then
yields an ordinary Lie subalgebra of dimension one greater than that
of the preceding primitive Lie algebra. Its restricted closure is the
primitive Lie algebra of the next Hopf subalgebra. The intermediate
terms of the flag are obtained by lifting a complete flag in the
corresponding abelian Lie quotient.

To prove Theorem~\ref{thm:unbounded}, we construct a restricted Lie algebra from derivations of a truncated divided-power algebra. For $p>2$, it is the restricted closure of a Zassenhaus algebra. The standard construction of its $p$-envelope can be found in \cite[Section~2.1]{Chen} for $p>3$. The normalizer of the standard Lie subalgebra of codimension one is used to prove the maximality in the restricted closure. For $p>2$, the uniqueness of that subalgebra in the Zassenhaus algebra excludes Hopf subalgebras of index $p$.

The paper is organized as follows. In Section~\ref{sec:restricted}, we recall some facts about restricted enveloping algebras and Hopf subalgebras. In Section~\ref{sec:quotients}, we prove Theorem~\ref{thm:quotients} and give its consequences. In Section~\ref{sec:maximal}, we prove Theorem~\ref{thm:unbounded}.
\section{Hopf subalgebras of restricted enveloping algebras}
\label{sec:restricted}

Using the restricted PBW
theorem \cite{Jacobson,SF}, we describe the Hopf subalgebras $K$ of $u(\mathfrak g)$ and determine
the elements $x\in u(\mathfrak g)$ satisfying
\[
\Delta(x)-x\otimes 1-1\otimes x\in K\otimes K.
\]

For related work on connected Hopf algebras and the primitive elements, see, e.g.,
\cite{Wang,NWW,WangIso,NWWPrimitive}.
For background on coalgebra Hochschild cohomology, see
\cite{SV,WZZ}. The conventions of Hopf algebras follow from \cite{Montgomery}.

\begin{definition}
	Let $\mathfrak g$ be a Lie algebra over $\kk$, where
	$\operatorname{char}\kk=p>0$. A \emph{$p$-operation} on
	$\mathfrak g$ is a map
	$a\mapsto a^{[p]}$ satisfying
	\begin{equation}
		\begin{split}
			(\alpha a)^{[p]}&=\alpha^pa^{[p]},\quad
			\operatorname{ad}(a^{[p]})=(\operatorname{ad}a)^p,\\
			(a+b)^{[p]}&=a^{[p]}+b^{[p]}+\sum_{i=1}^{p-1}s_i(a,b),
		\end{split}
	\end{equation}
	for $a,b\in\mathfrak g$ and $\alpha\in\kk$, where
	$i s_i(a,b)$ is the coefficient of $t^{i-1}$ in
	$(\operatorname{ad}(ta+b))^{p-1}(a)$.
	A Lie algebra equipped with a $p$-operation is called
	a \emph{restricted Lie algebra}.
\end{definition}

A Lie subalgebra $\mathfrak h$ of a restricted Lie algebra
$\mathfrak g$ is a \emph{restricted Lie subalgebra} if
$\mathfrak h^{[p]}\subseteq\mathfrak h$.
Similarly, a \emph{restricted ideal} is a Lie ideal
closed under the $p$-operation. The quotient by a restricted
ideal is again a restricted Lie algebra.

For a Lie algebra $L$, denote  by $U(L)$ the universal
enveloping algebra of $L$, which is a connected Hopf algebra with the elements of $L$ being primitive. The
\emph{restricted enveloping algebra} of restricted Lie algebra $\mathfrak g$ is
\[
u(\mathfrak g)=U(\mathfrak g)/\langle a^p-a^{[p]}\mid a\in\mathfrak g\rangle.
\]
Every restricted Lie subalgebra $\mathfrak h$ of $\mathfrak g$ determines a Hopf subalgebra $u(\mathfrak h)$ of $u(\mathfrak g)$.

\begin{definition}
	Let $L$ be a Lie subalgebra of a restricted Lie algebra
	$\mathfrak g$. The \emph{restricted closure}
	$\langle L\rangle_p$ is the smallest restricted Lie
	subalgebra of $\mathfrak g$ containing $L$.
\end{definition}

Thus $\langle L\rangle_p$ is a $p$-envelope of $L$
inside $\mathfrak g$. We write $a^{[p]^r}$ for
$r$ successive applications of the $p$-operation,
with $a^{[p]^0}=a$.

Let $H$ be a connected Hopf algebra, and
$H^+=\ker\epsilon$. The reduced coproduct is
\[
\overline{\Delta}:H^+\longrightarrow H^+\otimes H^+,
\qquad
\overline{\Delta}(x)=\Delta(x)-x\otimes1-1\otimes x.
\]

By the restricted PBW theorem, we describe the coalgebra structure of $u(\mathfrak g)$ and determine its Hopf subalgebras. The correspondence between Hopf subalgebras of $u(\mathfrak g)$ and restricted Lie subalgebras of $\mathfrak g$ is classical; see \cite{MilnorMoore,Sweedler}.

\begin{proposition}\label{prop:pbw}
	Let $\mathfrak g$ be a finite-dimensional restricted Lie algebra and
	 $\mathfrak h$  a restricted Lie subalgebra of $\mathfrak g$.
	Set $A=u(\mathfrak h)$ and $H=u(\mathfrak g)$.
	\begin{enumerate}
     \item There is a coalgebra retraction $r:H\to A$ with
		$r(1)=1$. Moreover, $H$ is connected and
		$\Pp(H)=\mathfrak g$.
		
	 \item If $x\in H^+$ satisfies $\overline{\Delta}(x)\in A^+\otimes A^+$,
		then $x=b+y$ for some $b\in A^+$ and
		$y\in\mathfrak g$. Moreover, for
		$y\in\mathfrak g\setminus\mathfrak h$, $\mathfrak g\cap(A+Ay)=\mathfrak h+\kk y$.
	\item Every Hopf subalgebra $K$ of $H$ satisfies $K=u(\Pp(K))$,
		where $\Pp(K)=\{x\in K\mid \Delta(x)=x\otimes 1+1\otimes x\}$ is a restricted Lie subalgebra of
		$\mathfrak g$.
	\end{enumerate}
\end{proposition}

\begin{proof}
	Let $\{a_1,\ldots,a_t\}$ be an ordered basis of $\mathfrak h$, extended to an ordered basis
	$a_1,\ldots,a_d$ of $\mathfrak g$.
	By the restricted PBW theorem, the monomials
	$a_1^{e_1}\cdots a_d^{e_d}$, with $0\leq e_i<p$,
	form a basis of $H$. Since $\Delta(a_i)=a_i\otimes 1+1\otimes a_i$, we have
	\begin{equation}\label{eq:pbw-coproduct}
		\Delta(a_1^{e_1}\cdots a_d^{e_d})=
		\sum_{0\leq f_i\leq e_i}\left(\prod_{i=1}^d\binom{e_i}{f_i}\right)a_1^{f_1}\cdots a_d^{f_d}
		\otimes a_1^{e_1-f_1}\cdots a_d^{e_d-f_d}.
	\end{equation}

	Let $C$ be the space spanned linearly by the monomials
	$a_{t+1}^{e_{t+1}}\cdots a_d^{e_d}$.
	By \eqref{eq:pbw-coproduct}, $C$ is a
	subcoalgebra of $H$, and multiplication in $H$ induces
	a coalgebra isomorphism
	\begin{equation}
		A\otimes C\xrightarrow{\ \simeq\ }H.
	\end{equation}
	Hence the map $\id_A\otimes\epsilon_C$ defines a coalgebra retraction $r:H\to A$ such that $r(1)=1$.
	
	Moreover, \eqref{eq:pbw-coproduct} identifies
	$H$, as a coalgebra, with a tensor product of
	truncated polynomial coalgebras with primitive
	generators. Thus $H$ is connected.
	Since $\binom{e_i}{f_i}\ne0$ for
	$0\leq f_i\leq e_i<p$, comparing the terms in \eqref{eq:pbw-coproduct}
	shows that $\Pp(H)=\mathfrak g$.

	For (2), set $b=r(x)\in A^+$. Since $\overline{\Delta}(x)\in A^+\otimes A^+$,
	\[
	\overline{\Delta}(b)
	=\overline{\Delta}(r(x))
	=(r\otimes r)\overline{\Delta}(x)
	=\overline{\Delta}(x).	\]
	Namely, $x-b$ is primitive. Hence there is some $y\in\mathfrak g$ such that $x=b+y$.
	If $y\in\mathfrak g\setminus\mathfrak h$, then one can extend an ordered basis of $\mathfrak h$ to an ordered
	basis of $\mathfrak g$ with $y$ as the next
	element. By the restricted PBW theorem, $\mathfrak g\cap(A+Ay)=\mathfrak h+\kk y$.

	Let $K$ be a Hopf subalgebra of $H$ with $\mathfrak l=\Pp(K)$, and set $B=u(\mathfrak l)$.
	Suppose $B\ne K$. Let $n$ be the least integer
	such that $K_n\not\subseteq B$, where
	$\{K_n\}$ is the coradical filtration of $K$.
	There is an element $x\in K_n\setminus B$
	with $\epsilon(x)=0$. Since
	$K_j\subseteq B$ for $j<n$, $\overline{\Delta}(x)\in B^+\otimes B^+$.
	By (2), $x=b+y$ with $b\in B^+$ and $y$ primitive.
	Then $y\in K$, so $y\in\mathfrak l\subseteq B$,
	contradicting $x\notin B$.
\end{proof}

\begin{remark}
	The coalgebra retraction in Proposition~\ref{prop:pbw}
	need not be an algebra map. For example, let
	$\mathfrak g$ have basis $x,y$ with
	\[
	[x,y]=y,\quad x^{[p]}=x,\quad y^{[p]}=0.
	\]
	The retraction onto $u(\kk y)$ obtained from the ordered basis $y,x$ satisfies $r(x)=0$,
	whereas $r([x,y])=r(y)=y$.
\end{remark}
\begin{remark}
	The coalgebra retraction in Proposition~\ref{prop:pbw}
	induces a retraction of the normalized cobar complexes.
	Consequently, the inclusion $A\subseteq H$ induces
	an injective map
	\begin{equation}
		\mathrm H^2_{\mathrm c}(A)
		\longrightarrow
		\mathrm H^2_{\mathrm c}(H),
	\end{equation}
	where $\mathrm H^\bullet_{\mathrm c}$ denotes coalgebra
	Hochschild cohomology with coefficients in the trivial
	bicomodule; see e.g. \cite{WZZ,Wang}.
	
	If $x\in H^+$ satisfies
	$\overline{\Delta}(x)\in A^+\otimes A^+$,
	then $\overline{\Delta}(x)$ is a coboundary in $A$.
	Proposition~\ref{prop:pbw}(2) gives an explicit
	choice of element whose reduced coproduct is
	$\overline{\Delta}(x)$, namely $r(x)$.
\end{remark}

By Proposition~\ref{prop:pbw}(3) and the restricted PBW theorem, complete index-$p$ towers of a finite-dimensional primitively generated connected Hopf algebra are described as follows.

\begin{proposition}\label{prop:towers}
	Let $\mathfrak g$ be a finite-dimensional restricted
	Lie algebra over $\kk$. Then complete restricted flags of $\mathfrak g$
	correspond to complete chains of Hopf subalgebras
	of $u(\mathfrak g)$ with successive index $p$.
\end{proposition}

\begin{remark}
	Complete restricted flags are stable under extensions.
	By Proposition~\ref{prop:towers}, for every
	exact sequence of finite-dimensional restricted Lie algebras
	\[
	0\longrightarrow\mathfrak a\longrightarrow\mathfrak g\longrightarrow\mathfrak q\longrightarrow0,
	\]
	$u(\mathfrak g)$ admits a complete index-$p$ tower if and
	only if both $u(\mathfrak a)$ and $u(\mathfrak q)$ do.
\end{remark}

\begin{remark}
	Over an algebraically closed field, every
	finite-dimensional solvable restricted Lie algebra
	has a complete flag of restricted Lie subalgebras,
	which can be chosen to consist of restricted ideals
	if the algebra is supersolvable; see
	\cite[proof of Proposition~5.2 and Lemma~5.1]{PST}.
\end{remark}

The following properties of restricted closures will be used in what follows; see
\cite[Proposition~1.1(1)]{Feldvoss}.

\begin{lemma}\label{lem:closure}
	Let $L$ be a Lie subalgebra of a restricted
	Lie algebra, and set $M=\langle L\rangle_p$.
	Then $[M,M]\subseteq L$.
	In particular, $L$ is a Lie ideal of $M$,
	and $M/L$ is abelian as a Lie algebra.
\end{lemma}

\section{Hopf quotients of iterated Hopf Ore extensions}
\label{sec:quotients}

We first show how a complete flag of a Lie algebra gives an iterated Hopf Ore extension. For related results on enveloping algebras and
IHOEs in characteristic zero, see \cite{BOZZ}.

\begin{lemma}\label{lem:ordinary-ore}
	Let $0=L_0\subsetneq L_1\subsetneq\cdots\subsetneq L_d=L$ be a complete flag of a finite-dimensional Lie algebra $L$.
	Then $U(L_0)\subsetneq U(L_1)\subsetneq\cdots\subsetneq U(L_d)=U(L)$
	is an IHOE over $\kk$.
\end{lemma}

\begin{proof}
	By assumption, $L_i=L_{i-1}\oplus\kk y_i$ for some $y_i\in L_i\setminus L_{i-1}$.
	For $a\in L_{i-1}$, there is $d_i(a)\in L_{i-1}$ such that $[y_i,a]=\lambda_i(a)y_i+d_i(a)$.
	Since $[y_i,[a,b]]=[[y_i,a],b]+[a,[y_i,b]]$ for $a,b\in L_{i-1}$, one has
	\[
	\begin{aligned}
		\relax [y_i,[a,b]]=&\lambda_i(a)\lambda_i(b)y_i+\lambda_i(a)d_i(b)+[d_i(a),b]-\lambda_i(b)\lambda_i(a)y_i-\lambda_i(b)d_i(a)+[a,d_i(b)]\\
		=&\lambda_i(a)d_i(b)-\lambda_i(b)d_i(a)+[d_i(a),b]+[a,d_i(b)]\in L_{i-1}.
	\end{aligned}
	\]
	On the other hand,
	\[
	[y_i,[a,b]]=\lambda_i([a,b])y_i+d_i([a,b]).
	\]
	Hence
	\[
	\lambda_i([a,b])=0,\qquad
	d_i([a,b])=\lambda_i(a)d_i(b)-\lambda_i(b)d_i(a)+[d_i(a),b]+[a,d_i(b)].
	\]
	
    Now
    \[
    [a+\lambda_i(a)1,b+\lambda_i(b)1]=[a,b]=[a,b]+\lambda_i([a,b])1.
    \]
    Thus the map $\phi_i: L_{i-1}\to U(L_{i-1})$ defined by
    $a\mapsto a+\lambda_i(a)1$ is a Lie algebra homomorphism.
    By the universal property of $U(L_{i-1})$, $\phi_i$ can extend
    uniquely to an algebra endomorphism $\sigma_i$ of
    $U(L_{i-1})$. One can easily check that $\sigma_i$
    is an automorphism whose inverse is determined by
    $a\mapsto a-\lambda_i(a)1$ for $a\in L_{i-1}$.

	For $a\in L_{i-1}$, we have
	\[
	y_i a-\sigma_i(a)y_i=d_i(a)\in U(L_{i-1}).
	\]
	For $a,b\in U(L_{i-1})$,
	\[
		y_i ab-\sigma_i(ab)y_i=(y_i a-\sigma_i(a)y_i)b+\sigma_i(a)(y_i b-\sigma_i(b)y_i)
	\]
	Induction on the number of factors from $L_{i-1}$ shows that $y_i a-\sigma_i(a)y_i\in U(L_{i-1})$ for all $a\in U(L_{i-1})$.
	Let $\delta_i(a)=y_i a-\sigma_i(a)y_i$ for all $a\in U(L_{i-1})$. It is clear that $\delta_i$ is a $\sigma_i$-derivation.
	
	Choose an ordered basis $z_1,\ldots,z_{i-1}$ of
	$L_{i-1}$ and place $y_i$ last in the resulting
	basis of $L_i$. By the PBW theorem, $\{z_1^{r_1}\cdots z_{i-1}^{r_{i-1}}y_i^s\mid r_1,\ldots,r_{i-1},s\geq0\}$
    form a basis of $U(L_i)$. Hence $U(L_i)=U(L_{i-1})[y_i;\sigma_i,\delta_i]$.
\end{proof}

\begin{proof}[Proof of Theorem~\ref{thm:quotients}]
	
	Suppose that there is a Hopf algebra epimorphism
	$\pi:T\twoheadrightarrow u(\mathfrak g)$, where $T$ admits an IHOE
	$\kk=T_0\subsetneq T_1\subsetneq\cdots\subsetneq T_r=T$ with $T_i=T_{i-1}[X_i;\sigma_i,\delta_i]$ for $1\leq i\leq r$.
	By \cite[Proposition~2.2(2)]{BZ}, $X_i$ can be chosen so that
	\[
	\Delta(X_i)-X_i\otimes1-1\otimes X_i\in T_{i-1}\otimes T_{i-1}.
	\]
	Replacing $X_i$ by $X_i-\epsilon(X_i)1$, there is $w_i\in T_{i-1}^+\otimes T_{i-1}^+$ such that
	\[
	\Delta(X_i)=1\otimes X_i+X_i\otimes1+w_i.
	\]

    Let $A_i=\pi(T_i)$, $\mathfrak h_i=\Pp(A_i)$, $x_i=\pi(X_i)$. By Proposition~\ref{prop:pbw}(3),
	$A_0=\kk$, $A_r=u(\mathfrak g)$, and $A_i=u(\mathfrak h_i)$ .

    Given an index $i$ with $A_{i-1}\subsetneq A_i$, $A_i$ is generated by $A_{i-1}$ and $x_i$ because $T_i$ is generated by $T_{i-1}$ and $X_i$.
    Moreover,
    \begin{equation}\label{eq:image-ore}
    	\overline{\Delta}(x_i)\in A_{i-1}^+\otimes A_{i-1}^+,\quad
    	x_iA_{i-1}\subseteq A_{i-1}+A_{i-1}x_i.
    \end{equation}
    Indeed, for $a=\pi(b)$ with $b\in T_{i-1}$, from the Ore relation,
    \[
    x_i a=\pi(X_i b)=\pi(\sigma_i(b))x_i+\pi(\delta_i(b))\in A_{i-1}x_i+A_{i-1}.
    \]

	By Proposition~\ref{prop:pbw}(2), there are $b_i\in A_{i-1}^+$ and
	$y_i\in\mathfrak h_i$ such that $x_i=b_i+y_i$. Since
	$A_i\ne A_{i-1}$, it follows that $y_i\notin\mathfrak h_{i-1}$ and then by \eqref{eq:image-ore},
	$y_iA_{i-1}\subseteq A_{i-1}+A_{i-1}y_i$.
	By the restricted PBW theorem, for $a\in\mathfrak h_{i-1}$, one has
	\[
	[y_i,a]\in\mathfrak h_i\cap(A_{i-1}+A_{i-1}y_i)=\mathfrak h_{i-1}+\kk y_i.
	\]
	Hence $L_i=\mathfrak h_{i-1}+\kk y_i$ is a Lie subalgebra of $\mathfrak h_i$.
	
	Since $A_i$ is generated by $A_{i-1}$ and $y_i$, and
	$u(\langle L_i\rangle_p)$ contains both, we have
	$A_i\subseteq u(\langle L_i\rangle_p)$. The reverse inclusion
	follows from $\langle L_i\rangle_p\subseteq\mathfrak h_i$.
	Thus $\mathfrak h_i=\langle L_i\rangle_p$.

	By Lemma~\ref{lem:closure},
	$[\mathfrak h_i,\mathfrak h_i]\subseteq L_i$.
	Hence $L_i$ is a Lie ideal of $\mathfrak h_i$ with
	abelian quotient. Every complete flag of vector subspaces
	of $\mathfrak h_i/L_i$ lifts to a flag of Lie algebras
	between $L_i$ and $\mathfrak h_i$.
	Since $\mathfrak h_{i-1}\subsetneq L_i$ and
	$\dim L_i=\dim\mathfrak h_{i-1}+1$, we obtain a complete
	flag from $\mathfrak h_{i-1}$ to $\mathfrak h_i$. Consequently, $\mathfrak g$ has a complete flag of Lie subalgebras.

	Conversely, suppose that $\mathfrak g$ has a complete flag of Lie
	subalgebras. By Lemma~\ref{lem:ordinary-ore}, $U(\mathfrak g)$ is an IHOE and hence $u(\mathfrak g)$ is a Hopf quotient of an IHOE $U(\mathfrak g)$.
\end{proof}

\begin{corollary}\label{cor:ihoe-quotient-subalgebras}
	Let $\mathfrak g$ be a finite-dimensional restricted Lie algebra over $\kk$.
	If $u(\mathfrak g)$ is a Hopf quotient of an IHOE, then so is every
	Hopf subalgebra of $u(\mathfrak g)$.
\end{corollary}

\begin{proof}
	Let $K$ be a Hopf subalgebra of $u(\mathfrak g)$. By
	Proposition~\ref{prop:pbw}(3), there is some restricted Lie subalgebra $\mathfrak h$ of $\mathfrak g$ such that $K=u(\mathfrak h)$.
	By Theorem~\ref{thm:quotients},  $\mathfrak g$ has a complete flag
	$(\mathfrak g_i)_{i=0}^n$ of ordinary Lie subalgebras. Since
	\[
	\dim(\mathfrak h\cap\mathfrak g_i)-\dim(\mathfrak h\cap\mathfrak g_{i-1})\leq 1,
	\]
	the distinct terms of $(\mathfrak h\cap\mathfrak g_i)_{i=0}^n$
	form a complete flag of Lie subalgebras in $\mathfrak h$ and the assertion follows by Theorem~\ref{thm:quotients}.
\end{proof}

\begin{remark}
	By \cite[Theorem~5.6]{YuZhou}, every left or right coideal
	subalgebra of an IHOE over a field of characteristic zero
	is an iterated Ore extension of the base field.
\end{remark}

\begin{corollary}\label{cor:composition}
	Suppose $\kk$ is algebraically closed and $p>2$.
	Let $\mathfrak g$ be a finite-dimensional restricted Lie
	algebra over $\kk$. Then $u(\mathfrak g)$ is a Hopf quotient
	of an IHOE if and only if every composition factor of the
	underlying Lie algebra of $\mathfrak g$ is isomorphic to
	a one-dimensional Lie algebra, a three-dimensional split
	simple Lie algebra, or a Zassenhaus algebra.
\end{corollary}

\begin{proof}
	By \cite[Theorem~2.8 and Corollary~2.5]{BTV},
	$\mathfrak g$ has a complete flag of Lie subalgebras if
	and only if its composition factors are of the stated
	types. The assertion follows from
	Theorem~\ref{thm:quotients}.
\end{proof}

We regard $\mathfrak{sl}_n$ as a restricted Lie algebra
in $M_n(\kk)$, with $p$-operation $a^{[p]}=a^p$.
When $p\mid n$, write
$\mathfrak{psl}_n=\mathfrak{sl}_n/\kk I_n$.

\begin{proposition}\label{prop:sln-no-flag}
	Suppose that $\kk$ is algebraically closed of
	characteristic $p>0$. For every $n\geq3$,
	$\mathfrak{sl}_n$ has no complete flag of ordinary
	Lie subalgebras.
\end{proposition}

\begin{proof}
	Let $S$ be the quotient of $\mathfrak{sl}_n$ by its
	center. Then $S$ is simple \cite{Jacobson1937}, and
	\[
	\dim S=
	\begin{cases}
		n^2-1,&p\nmid n,\\
		n^2-2,&p\mid n.
	\end{cases}
	\]
	
	If $p=2$, then $\dim S$ is even. By
	\cite[Lemma~2.2]{BTV}, a complete flag in $\mathfrak{sl}_n$
	descends to $S$. However, by \cite[Proposition~2.4]{BTV}, a simple
	Lie algebra with a complete flag has odd dimension, a contradiction.
	
   Suppose now that $p>2$ and $\mathfrak{sl}_n$ has a
   complete flag. By Theorem~\ref{thm:quotients},
   $u(\mathfrak{sl}_n)$ is a Hopf quotient of an IHOE.
   Since $S$ is a composition factor of $\mathfrak{sl}_n$
   and $\dim S>3$, Corollary~\ref{cor:composition}
   shows that $S$ is a Zassenhaus algebra.

   On the other hand, $\dim S$ is not a power of $p$, which contradicts the fact that every
   Zassenhaus algebra has dimension a power of $p$. Indeed,
   if $p\mid n$, then $n^2-2\equiv-2\not\equiv0\pmod p$. Otherwise, $\dim S=n^2-1$, which can not be a power of $p$.
\end{proof}

\begin{corollary}\label{cor:sln}
	Suppose that $\kk$ is algebraically closed of characteristic $p>0$.
	For every $n\geq3$, $u(\mathfrak{sl}_n)$ is not a Hopf quotient
	of an IHOE and admits no complete index-$p$ tower.
\end{corollary}

\begin{proof}
	The first assertion follows from Proposition~\ref{prop:sln-no-flag}
	and Theorem~\ref{thm:quotients}. By Proposition~\ref{prop:towers}, a
	complete index-$p$ tower would give a complete restricted flag, hence
	a complete flag of ordinary Lie subalgebras.
\end{proof}

\begin{proposition}\label{prop:ordinary-enveloping-ihoe}
	Let $L$ be a finite-dimensional Lie algebra over a field
	$\kk$. Then $U(L)$ is an IHOE if and only if $L$ has a
	complete flag of Lie subalgebras.
\end{proposition}

\begin{proof}
	If $L$ has a complete flag, then by Lemma~\ref{lem:ordinary-ore}, $U(L)$ is an IHOE. Conversely, suppose that
	$U(L)$ is an IHOE, with chain
	\[
	\kk=H_0\subsetneq H_1\subsetneq\cdots\subsetneq H_n=U(L).
	\]
	
	Suppose that $\operatorname{char}\kk=0$.
	Each $H_i$ is connected and cocommutative. By the
	Cartier--Kostant--Milnor--Moore theorem,
	$H_i=U(L_i)$, where $L_i=P(H_i)\subseteq L$.
	Extend the tower to an algebraic closure of $\kk$ and apply
	\cite[\S1.4]{BOZZ} to obtain $\operatorname{GKdim}H_i=i$,
	using invariance of GK-dimension under field extension.
	By PBW, $\dim L_i=i$. Thus
	\[
	0=L_0\subsetneq L_1\subsetneq\cdots\subsetneq L_n=L
	\]
	is a complete flag of Lie subalgebras.
	
	Now suppose that $\operatorname{char}\kk=p>0$.
	By the Ado--Iwasawa theorem
	\cite[Chapter~VI, \S3]{Jacobson}, embed $L$ into
	$\mathfrak{gl}(V)$ for some finite-dimensional vector space
	$V$. Let $L_p$ be the restricted Lie subalgebra generated
	by $L$, with $p$-operation $x^{[p]}=x^p$.
	The inclusion $L\hookrightarrow L_p$ induces a Hopf algebra epimorphism $U(L)\longrightarrow u(L_p)$.
	By Theorem~\ref{thm:quotients}, $L_p$ has a complete flag
	of ordinary Lie subalgebras. Intersecting this flag with
	$L$ and deleting repetitions gives a complete flag of $L$.
\end{proof}

\begin{remark}
	Over an algebraically closed field of characteristic zero,
	Proposition~\ref{prop:ordinary-enveloping-ihoe} recovers
	the characterization in \cite[\S1.5]{BOZZ}, which states
	that $U(L)$ is an IHOE if and only if every nonabelian
	simple composition factor of $L$ is isomorphic to
	$\mathfrak{sl}_2$. By the Levi decomposition and
	\cite[Theorem~2.7]{BTV}, it is exactly when $L$
	has a complete flag of Lie subalgebras.
\end{remark}

\begin{remark}
	Hopf quotients of Hopf quotients of IHOEs are again Hopf
	quotients of IHOEs. If $\mathfrak a$ is a restricted ideal of
	$\mathfrak g$, consecutive images of the terms of a complete Lie flag
	under $\mathfrak g\to\mathfrak g/\mathfrak a$ differ in dimension by at
	most one. Deleting repetitions gives a complete flag of
	$\mathfrak g/\mathfrak a$.
\end{remark}

\begin{corollary}\label{cor:lie-extensions-ihoe}
	Let
	$0\to\mathfrak a\to\mathfrak g\xrightarrow{q}
	\mathfrak q\to0$
	be an exact sequence of finite-dimensional Lie algebras
	over $\kk$. Then:
	\begin{enumerate}
		\item $U(\mathfrak g)$ is an IHOE if and only if both
		$U(\mathfrak a)$ and $U(\mathfrak q)$ are IHOEs.
		\item If the sequence is an exact sequence of restricted
		Lie algebras, then $u(\mathfrak g)$ is a Hopf quotient
		of an IHOE if and only if both $u(\mathfrak a)$ and
		$u(\mathfrak q)$ are Hopf quotients of IHOEs.
	\end{enumerate}
\end{corollary}

\begin{proof}
	Identify $\mathfrak a$ with $\ker q$. A complete flag of
	$\mathfrak g$ induces complete flags of $\mathfrak a$
	and $\mathfrak q$ by intersection and image, after
	deleting repetitions. Conversely, complete flags of
	$\mathfrak a$ and $\mathfrak q$ give a complete flag
	of $\mathfrak g$ by taking inverse images under $q$.
	Consequently, the assertion follows from
	Proposition~\ref{prop:ordinary-enveloping-ihoe} and
	Theorem~\ref{thm:quotients}.
\end{proof}

\begin{remark}
	Part~(2) of Corollary \ref{cor:lie-extensions-ihoe} can also be stated in terms of exact sequences
	of Hopf algebras. Let
	$\kk\to A\to H\to Q\to\kk$ be exact, where $H$ is
	finite-dimensional and primitively generated. Identify
	$H$ with $u(\mathfrak g)$. By
	Proposition~\ref{prop:pbw}(3), $A=u(\mathfrak a)$ for
	a restricted Lie subalgebra $\mathfrak a$ of $\mathfrak g$.
	Since $A$ is normal, $\mathfrak a$ is a restricted ideal,
	and hence
	\[
	Q=H/HA^+\cong u(\mathfrak g/\mathfrak a).
	\]
	Thus $H$ is a Hopf quotient of an IHOE if and only if
	both $A$ and $Q$ are Hopf quotients of IHOEs.
\end{remark}

\begin{remark}\label{rem:extension-counterexample}
	The primitively generated hypothesis in the preceding remark
	cannot be dropped. Over every field $\kk$ of characteristic
	$p>0$, let $\mathfrak p$ be the parabolic
	subalgebra of $\mathfrak{sl}_3(\kk)$ stabilizing the
	one-dimensional subspace $\kk e_1$, and set
	$W=\kk E_{21}\oplus\kk E_{31}$, where the $E_{ij}$
	are matrix units. Both are restricted Lie subalgebras.
	By the restricted PBW theorem, multiplication induces
	a linear isomorphism
	$u(\mathfrak p)\otimes u(W)\cong u(\mathfrak{sl}_3)$.
	Reordering products $ja$, for $j\in u(W)$ and
	$a\in u(\mathfrak p)$, gives a matched pair of actions
	\[
	\triangleright:u(W)\otimes u(\mathfrak p)\to u(\mathfrak p),
	\qquad
	\triangleleft:u(W)\otimes u(\mathfrak p)\to u(W),
	\]
	characterized by
	\[
	ja=(j_{(1)}\triangleright a_{(1)})
	(j_{(2)}\triangleleft a_{(2)}).
	\]
	The associated bi-smash product
	$H_p=u(W)^*\#u(\mathfrak p)$ fits into the exact sequence
	\[
	\kk\longrightarrow u(W)^*\longrightarrow H_p
	\longrightarrow u(\mathfrak p)\longrightarrow\kk,
	\]
	see e.g. \cite{MasuokaExt}. Both end terms are
	restricted enveloping algebras and Hopf quotients
	of IHOEs. Hence $H_p$ is connected and
	$\dim H_p=p^8$. By Appendix~\ref{app:extension-counterexample},
	$H_p$ is not a Hopf quotient of an IHOE. It follows
	from the preceding remark that $H_p$ is not
	primitively generated.
\end{remark}
\section{Maximal Hopf subalgebras and divided-power derivations}
\label{sec:maximal}

Throughout $\kk$ is an algebraically closed field of characteristic $p>0$. Let $\mathfrak g$ be a restricted Lie algebra and $\mathfrak h$ a restricted Lie subalgebra of $\mathfrak g$.   Denote by $N_{\mathfrak g}(\mathfrak h)=\{z\in\mathfrak g:[z,\mathfrak h] \subseteq\mathfrak h\}$ the normalizer of $\mathfrak h$ in $\mathfrak g$. We first study when $\mathfrak h$ can be a maximal proper restricted Lie subalgebra
of $\mathfrak g$.

\begin{proposition}\label{prop:normalizer}
	Let $\mathfrak g$ be a finite-dimensional restricted Lie algebra over
	$\kk$, and  $L$  a Lie subalgebra of $\mathfrak g$ with
	$\langle L\rangle_p=\mathfrak g$. Suppose that
	$\mathfrak h$ is a restricted Lie subalgebra of
	$\mathfrak g$ and is also a maximal proper Lie subalgebra of $L$. Then
	$\mathfrak h$ is a maximal proper restricted Lie subalgebra of
	$\mathfrak g$ if and only if
	\begin{equation}
		N_{\mathfrak g}(\mathfrak h)=\mathfrak h
		\quad\text{or}\quad
		\dim(\mathfrak g/\mathfrak h)=1.
	\end{equation}
\end{proposition}
\begin{proof}
    If $\dim(\mathfrak g/\mathfrak h)=1$, it is clear that $\mathfrak h$ is maximal. Suppose that $N_{\mathfrak g}(\mathfrak h)=\mathfrak h$.
	Let $\mathfrak l$ be any proper restricted Lie subalgebra of
	$\mathfrak g$ containing $\mathfrak h$. Since
	$\langle L\rangle_p=\mathfrak g$, it follows that $\mathfrak l\cap L\ne L$.
	As $\mathfrak h$ is maximal proper Lie subalgebra of $L$, one has
	$\mathfrak l\cap L=\mathfrak h$. By Lemma~\ref{lem:closure},
	$[\mathfrak g,\mathfrak g]\subseteq L$, and hence
	$[\mathfrak l,\mathfrak h]\subseteq \mathfrak l\cap L=\mathfrak h$.
	Thus $\mathfrak l\subseteq N_{\mathfrak g}(\mathfrak h)=\mathfrak h$, that is, $\mathfrak h$ is maximal.

	Conversely, suppose that $\mathfrak h$ is a maximal
	proper restricted Lie subalgebra of $\mathfrak g$. Since $N_{\mathfrak g}(\mathfrak h)$ is a restricted Lie subalgebra of $\mathfrak g$,
	it follows that $N_{\mathfrak g}(\mathfrak h)$ is either
	$\mathfrak h$ or $\mathfrak g$.
	If $N_{\mathfrak g}(\mathfrak h)=\mathfrak g$, then
	$\mathfrak h$ is a restricted ideal of $\mathfrak g$.
	Set $Q=\mathfrak g/\mathfrak h$. By maximality,
	$Q=\langle x\rangle_p$ for any nonzero $x\in Q$ and is abelian
	by Lemma~\ref{lem:closure}, which implies that $Q$ is supersolvable. Since $\kk$ is
	algebraically closed, by \cite[Lemma~5.1]{PST}, $Q$ has a one-dimensional restricted Lie
	subalgebra, which forces $\dim Q=1$.
\end{proof}

\begin{proposition}\label{prop:last-ore}
	Let $\mathfrak g$ be a finite-dimensional restricted
	Lie algebra, and let $L$ be a Lie subalgebra of
	$\mathfrak g$ with a complete flag. Suppose that
	$\langle L\rangle_p=\mathfrak g$. Then the inclusion induces a Hopf algebra epimorphism
	$\pi:U(L)\twoheadrightarrow u(\mathfrak g)$, where $U(L)$ is an IHOE over $\kk$.
	
	Moreover, if $\mathfrak h\subseteq L$ is a restricted
	Lie subalgebra of $\mathfrak g$ with
	$\dim(L/\mathfrak h)=1$, the IHOE can be chosen
	with last two terms $U(\mathfrak h)\subsetneq U(L)$.
	In this case, $\pi(U(\mathfrak h))=u(\mathfrak h)$,
	and the last Ore generator is primitive.
\end{proposition}

\begin{proof}
	 By Lemma~\ref{lem:ordinary-ore}, $U(L)$ is an IHOE over $\kk$. The inclusion $L\subseteq\mathfrak g$ induces a Hopf
	algebra homomorphism $\pi:U(L)\to u(\mathfrak g)$, whose image
	is a Hopf subalgebra of $u(\mathfrak g)$ containing $L$. By
	Proposition~\ref{prop:pbw}(3), there is some restricted Lie subalgebra
	$\mathfrak a$ containing $L$ such that $\operatorname{im}\pi=u(\mathfrak a)$. Since
	$\langle L\rangle_p=\mathfrak g$, one has
	$\mathfrak a=\mathfrak g$, which implies that $\pi$ is surjective.
	
	If $\dim(L/\mathfrak h)=1$, then there is a complete flag
	$0=L_0\subsetneq\cdots\subsetneq L_d=L$. The sequence $L_i\cap\mathfrak h$ (after removing repetitions) forms a complete flag of
	$\mathfrak h$. By Lemma~\ref{lem:ordinary-ore},  the sequence $L_i\cap\mathfrak h$ with appending $L$ gives an IHOE with last two terms
	$U(\mathfrak h)\subsetneq U(L)$. Furthermore,
	any $y\in L\setminus\mathfrak h$ may be chosen as the last Ore
	generator in Lemma~\ref{lem:ordinary-ore}, which is primitive in $U(L)$.
	The image of $U(\mathfrak h)$ is $u(\mathfrak h)$.
\end{proof}

Now we construct a Lie algebra $L_m$ of derivations of a truncated
divided-power algebra, together with a codimension-one
subalgebra $\mathfrak h_m\subset L_m$ that is  a restricted Lie subalgebra of
$\mathfrak g_m=\langle L_m\rangle_p$ and satisfies
$\dim(\mathfrak g_m/\mathfrak h_m)=m$.
For $p>2$, we also show that $u(\mathfrak g_m)$ has no
Hopf subalgebra of index $p$.

\begin{definition}\label{def:zassenhaus}
	Fix $m\geq2$ and set $q=p^m$. Let $\mathcal O:=\mathcal O(1;m)$
	be the divided-power algebra with basis
	$\{x^{(a)}:0\leq a<q\}$, unit $x^{(0)}=1$, and
	multiplication
	\begin{equation}
		x^{(a)}x^{(b)}=
		\begin{cases}
			\binom{a+b}{a}x^{(a+b)},&a+b<q,\\
			0,&a+b\geq q.
		\end{cases}
	\end{equation}
	Let $f(0)$ be the coefficient of $x^{(0)}$ in $f\in\mathcal O$ and $\mathcal O(1;m)^+$ the ideal spanned by $x^{(a)}$ with $a>0$. Set $x=x^{(1)}$. The standard
	derivation $D$ is given by
	\[
	D(x^{(0)})=0,\qquad
	D(x^{(a)})=x^{(a-1)}\quad \text{for\ }1\leq a<q.
	\]
	Set
	\[
	\begin{split}
		L_m&=\mathcal O D,\qquad
		\mathfrak h_m=\mathcal O(1;m)^+D,\\
		\mathfrak g_m&=L_m+\sum_{j=1}^{m-1}\kk D^{p^j}\subseteq\operatorname{Der}_{\kk}(\mathcal O(1;m)).
	\end{split}
	\]
\end{definition}

For $f\in\mathcal O$, $fD$ denotes the derivation $g\mapsto fD(g)$,
and $D^{p^j}$ is the $p^j$-fold composition of $D$.
Each $D^{p^j}$ is a derivation by the iterated Leibniz rule in
characteristic $p$. Expanding the commutators gives
\begin{equation}\label{eq:operator-brackets}
	[fD,gD]=(fD(g)-gD(f))D,\qquad
	[D^{p^j},fD]=D^{p^j}(f)D
\end{equation}
for $f,g\in\mathcal O$ and $1\leq j<m$. The powers of $D$ commute.
In particular, $L_m$ is a Lie algebra and $\mathfrak h_m$ is a Lie
subalgebra, since $\mathcal O(1;m)^+$ is an ideal.

\begin{remark}
	In the standard notation, $L_m=W(1;m)$ and
	$\mathfrak h_m=W(1;m)_{(0)}$. For $p>2$, $L_m$ is the
	simple Zassenhaus algebra \cite[\S5]{Feldvoss}. With $e_i=x^{(i+1)}D$ for
	$-1\leq i\leq q-2$, the standard grading gives the complete flag
	\[
	0\subsetneq\kk e_{q-2}\subsetneq\langle e_{q-3},e_{q-2}\rangle\subsetneq\cdots\subsetneq\langle e_0,\ldots,e_{q-2}\rangle
	=\mathfrak h_m\subsetneq L_m.
	\]
\end{remark}

\begin{lemma}\label{lem:restricted-closure}
	The Lie algebra $\mathfrak g_m$ is a restricted Lie
	subalgebra of $\operatorname{Der}_{\kk}(\mathcal O)$,
	with $p$-operation given by operator powers. Moreover, $\langle L_m\rangle_p=\mathfrak g_m$.
\end{lemma}
\begin{proof}
	By \eqref{eq:operator-brackets}, $\mathfrak g_m$ is a Lie
	subalgebra of $\operatorname{Der}_{\kk}(\mathcal O)$.
	
	For $a>0$, we have $(x^{(a)})^p=0$. Indeed, it is clear if
	$pa\geq q$. If $pa<q$, the coefficient of $x^{(pa)}$
	in $(x^{(a)})^p$ contains the factor $\binom{pa}{a}$,
	which vanishes by Lucas's theorem, see e.g. \cite[Theorem~1]{Fine}. Hence $f^p=f(0)^p$ for all
	$f\in\mathcal O$. By Hochschild's identity \cite{Hochschild55}
	(see \cite[Theorem~25.5]{Matsumura}),
	\[
	(fD)^p=f(0)^pD^p+(fD)^{p-1}(f)D\in L_m+\kk D^p.
	\]
	Since $(D^{p^j})^p=D^{p^{j+1}}$ and $D^{p^m}=0$,
	the Jacobson formula implies that $\mathfrak g_m$
	is a restricted Lie subalgebra. From $D\in L_m$, one has $D^{p^j}\in\langle L_m\rangle_p$ for all
	$j\geq 1$. Thus $\langle L_m\rangle_p=\mathfrak g_m$.
	
	If $f\in\mathcal O^+$, then $f^p=0$ and
	$(fD)^{p-1}(f)\in\mathcal O^+$. Hence $\mathfrak h_m$
	is also a restricted Lie subalgebra.
\end{proof}

\begin{lemma}\label{lem:dimension-gm}
	$\dim L_m=q$, $\dim\mathfrak h_m=q-1$ and
	$\dim\mathfrak g_m=q+m-1$.
	In particular,
	$\dim(\mathfrak g_m/\mathfrak h_m)=m$.
\end{lemma}

\begin{proof}
	The map $\mathcal O\to L_m$, $f\mapsto fD$, is
	injective, since $(fD)(x)=f$. Hence
	$\dim L_m=q$ and $\dim\mathfrak h_m=q-1$.
	
	We show that $D^p,\ldots,D^{p^{m-1}}$ are linearly
	independent modulo $L_m$. Suppose that, for some
	$f\in\mathcal O$ and $c_j\in\kk$,
	\[
	\sum_{j=1}^{m-1}c_jD^{p^j}=fD.
	\]
	Evaluating the relation at $x$, and using
	$D(x)=1$ and $D^2(x)=0$, one has $f=0$. For
	$1\leq r<m$, we have
	\[
	D^{p^j}(x^{(p^r)})=
	\begin{cases}
		x^{(p^r-p^j)},&j\leq r,\\
		0,&j>r,
	\end{cases}
	\]
	and the relation at $x^{(p^r)}$ reads
	\[
	\sum_{j=1}^{r}c_jx^{(p^r-p^j)}=0.
	\]
	Induction on $r$ yields $c_j=0$ for all $1\leq j<m$.
\end{proof}

\begin{lemma}\label{lem:normalizer-gm}
$N_{\mathfrak g_m}(\mathfrak h_m)=\mathfrak h_m$.
\end{lemma}
\begin{proof}
	Let $z\in N_{\mathfrak g_m}(\mathfrak h_m)$ and write
	\[
	z=fD+\sum_{j=1}^{m-1}c_jD^{p^j}.
	\]
	For $1\leq t<m$, we have
	\[
	[z,x^{(p^t)}D]=
	\left(
	fx^{(p^t-1)}-x^{(p^t)}D(f)+\sum_{j=1}^{t}c_jx^{(p^t-p^j)}
	\right)D
	\in\mathfrak h_m.
	\]
	Since $fx^{(p^t-1)},x^{(p^t)}D(f)\in\mathcal O^+$,
	the constant term of the expression in parentheses
	is $c_t$. Hence $c_t=0$ for all $1\leq t<m$.
	
	Now $z=fD$ and
	\[
	[z,xD]=(f-xD(f))D\in\mathfrak h_m.
	\]
	Since $xD(f)\in\mathcal O^+$, we have
	$f\in\mathcal O^+$ and thus $z\in\mathfrak h_m$.
	Therefore $N_{\mathfrak g_m}(\mathfrak h_m)=\mathfrak h_m$.
\end{proof}

\begin{remark}
	For $p>2$, $\mathfrak g_m$ is a minimal $p$-envelope
	of $L_m$ in the sense of \cite[Section~1]{Feldvoss}.
	Indeed, $L_m$ is an ideal of $\mathfrak g_m$ and
	$\mathfrak g_m=\langle L_m\rangle_p$. The adjoint
	representation of $\mathfrak g_m$ on $L_m$ is faithful.
	To see this, let $z$ belong to its kernel. Then
	\[
	z\in N_{\mathfrak g_m}(\mathfrak h_m)=\mathfrak h_m.
	\]
	Write $z=fD$ with $f\in\mathcal O^+$. Since
	$[D,fD]=D(f)D=0$ and $\ker D=\kk$, we have $f=0$.
\end{remark}
\begin{lemma}\label{lem:hyperplanes}
	Suppose that $p>2$ and $m\geq2$. Then
	$\mathfrak h_m=\mathcal O(1;m)^+D$ is the unique
	Lie subalgebra of codimension one in $L_m=\mathcal O D$.
\end{lemma}

\begin{proof}
	The subalgebra $\mathfrak h_m$ has codimension one in $L_m$.
	Since $L_m$ is simple, $\mathfrak h_m$ contains no nonzero ideal of $L_m$.
	Since $\dim L_m=q>2$, $L_m\simeq L_{q-2}(\Gamma)$ in Amayo's notation, where $\dim L_r(\Gamma)=r+2$, see, e.g., \cite[Theorem~4.5]{TowersChains} for details.
	As $q-2>1$ is odd, by \cite[Theorem~4.6(i)]{TowersChains}, $L_m$ has only one subalgebra of codimension one.
\end{proof}

\begin{proof}[Proof of Theorem~\ref{thm:unbounded}]
	Fix $m\geq2$ and let $L_m$, $\mathfrak h_m$ and
	$\mathfrak g_m$ be as in Definition~\ref{def:zassenhaus}.
	Set $H=u(\mathfrak g_m)$ and $A=u(\mathfrak h_m)$.
	Clearly, $H$ is finite-dimensional cocommutative connected.
	
	By Lemmas~\ref{lem:restricted-closure} and
	\ref{lem:normalizer-gm}, we have
	$\langle L_m\rangle_p=\mathfrak g_m$ and
	$N_{\mathfrak g_m}(\mathfrak h_m)=\mathfrak h_m$.
	Since $\mathfrak h_m$ has codimension one in $L_m$,
	Proposition~\ref{prop:normalizer} implies that $A$
	is a maximal proper Hopf subalgebra of $H$.
	By the restricted PBW theorem and
	Lemma~\ref{lem:dimension-gm},
	\[
	[H:A]=p^{\dim\mathfrak g_m-\dim\mathfrak h_m}=p^m.
	\]
	
	By the complete flag of $L_m$ above and
	Proposition~\ref{prop:last-ore}, $U(L_m)$ is the IHOE
	whose last two terms are
	$U(\mathfrak h_m)\subsetneq U(L_m)$.
	The inclusion $L_m\subseteq\mathfrak g_m$ induces
	a Hopf algebra epimorphism $\pi:U(L_m)\twoheadrightarrow H$
	with $\pi(U(\mathfrak h_m))=A$.
	
	For $a=fD\in\mathfrak h_m$, denote by $\lambda(a)$
	the coefficient of $x^{(1)}$ in $f$. Then
	\[
	[D,a]=\lambda(a)D+d(a),
	\qquad
	d(a)=(D(f)-\lambda(a))D\in\mathfrak h_m.
	\]
	By Lemma~\ref{lem:ordinary-ore},
	\[
	U(L_m)=U(\mathfrak h_m)[D;\sigma,\delta],
	\]
	where $\sigma(a)=a+\lambda(a)1$ and
	$\delta(a)=d(a)$ for $a\in\mathfrak h_m$.
	Here $D$ is primitive in $U(L_m)$.
	The images of the last two terms are $A\subsetneq H$,
	with no intermediate Hopf subalgebra. Consequently, (1) and (2) hold.
	
	Suppose that $p>2$ and that $H$ has a Hopf
	subalgebra $R$ of index $p$. By
	Proposition~\ref{prop:pbw}(3) and the restricted PBW
	theorem, there is a restricted Lie subalgebra $\mathfrak r$ of
	codimension one in $\mathfrak g_m$ such that $R=u(\mathfrak r)$.
	Since $\langle L_m\rangle_p=\mathfrak g_m$, we have
	$L_m\nsubseteq\mathfrak r$. Thus
	$\mathfrak r\cap L_m$ has codimension one in $L_m$.
	By Lemma~\ref{lem:hyperplanes},
	$\mathfrak r\cap L_m=\mathfrak h_m$. However, from Proposition~\ref{prop:normalizer}, $\mathfrak h_m$ is a maximal proper
	restricted Lie subalgebra of $\mathfrak g_m$. Hence
	$\mathfrak r=\mathfrak h_m$, which contradicts $\dim(\mathfrak g_m/\mathfrak h_m)=m\geq2$.
	Therefore, $H$ has no Hopf subalgebra of index $p$.
\end{proof}

\appendix
\section{An exact extension that is not an IHOE quotient}
\label{app:extension-counterexample}

Recall that $H_p$ fits into the exact sequence

\[
\kk\longrightarrow A\longrightarrow H_p
\xrightarrow{q}Q\longrightarrow\kk.
\]
where $A=u(W)^*$, $Q=u(\mathfrak p)$ and $q(t\#a)=\epsilon(t)a$. Then $H_p$ has a right $Q$-comodule
structure given by $\rho=(\id\otimes q)\Delta
=\id_A\otimes\Delta_Q$.

Let $w_1=E_{21}$ and $w_2=E_{31}$, and let $t_i$
be the functional dual to $w_i$ in the restricted PBW
basis of $J=u(W)$. Since $W$ is abelian and $w_i^{[p]}=0$ for $i=1,2$,
we have $J=\kk[w_1,w_2]/(w_1^p,w_2^p)$ and
$A=J^*\cong\kk[t_1,t_2]/(t_1^p,t_2^p)$, where
$t_1,t_2$ are primitive. Thus $A$ is a Hopf quotient of the
polynomial IHOE on two primitive generators.

Set
\[
E=\kk E_{12}\oplus\kk E_{13},\qquad
\mathfrak d=\operatorname{span}_{\kk}
\{E_{22}-E_{11},E_{33}-E_{11},E_{23},E_{32}\}.
\]
Then $\mathfrak p=\mathfrak d\oplus E$. The spans of the
initial segments of the ordered basis
\[
E_{12},\ E_{13},\ E_{22}-E_{11},\ E_{33}-E_{11},\
E_{23},\ E_{32}
\]
are Lie subalgebras of $\mathfrak p$. Hence $\mathfrak p$
has a complete flag of Lie subalgebras. By
Theorem~\ref{thm:quotients}, $Q$ is a Hopf quotient of an IHOE.

For $X=(x_{ij})\in\mathfrak{sl}_3(\kk)$, set $\operatorname{pr}_{\mathfrak p}(X)=X-x_{21}E_{21}-x_{31}E_{31}$.
For $y\in\mathfrak p$, set
$F_i(y)=\operatorname{pr}_{\mathfrak p}[w_i,y]$.
The relation $w_i y=yw_i+[w_i,y]$ gives
$w_i\triangleright y=F_i(y)$. Since
$F_i(E)\subseteq\mathfrak d$ and $F_i(\mathfrak d)=0$,
we have $F_iF_j=0$ for all $i,j$. The coaction dual
to $\triangleright$ is
\[
\mu(y)=y\otimes1+\sum_{i=1}^2F_i(y)\otimes t_i.
\]
Identifying $A$ with $A\#1$ and putting
$\widetilde y=1\#y$, we obtain
\begin{equation}\label{eq:parabolic-lift}
	\overline{\Delta}(\widetilde y)
	=\sum_{i=1}^2\widetilde{F_i(y)}\otimes t_i.
\end{equation}

\begin{lemma}\label{lem:parabolic-intermediate}
	Let $C$ be a Hopf subalgebra of $H_p$ containing $A$.
	Then $C=A\otimes u(\mathfrak b)$ as a subspace of
	$A\otimes Q$, where $\mathfrak b$ is a restricted Lie
	subalgebra of $\mathfrak p$ satisfying
	$F_i(\mathfrak b)\subseteq\mathfrak b$ for $i=1,2$.
\end{lemma}

\begin{proof}
	Set $Q'=q(C)$. Since $\rho(C)\subseteq C\otimes Q'$
	and $\rho=\id_A\otimes\Delta_Q$, we have
	$C\subseteq A\otimes Q'$. On the other hand,
	$C^{\operatorname{co}q}=C\cap A=A$, so
	$\dim C=\dim A\dim Q'$. Hence $C=A\otimes Q'$.
	By Proposition~\ref{prop:pbw}(3), there is some restricted Lie subalgebra $\mathfrak b$
	of $\mathfrak p$ such that $Q'=u(\mathfrak b)$.
	
	For $y\in\mathfrak b$, one has $\widetilde y\in C$ and
	\[
	(q\otimes\id)\overline{\Delta}(\widetilde y)
	=\sum_{i=1}^2 F_i(y)\otimes t_i\in Q'\otimes A.
	\]
	Thus $F_i(y)\in Q'\cap\mathfrak p=\mathfrak b$
	for $i=1,2$.
\end{proof}

\begin{lemma}\label{lem:parabolic-hyperplane}
	There is no Lie subalgebra of codimension one in
	$\mathfrak p$ that is stable under both $F_1$ and $F_2$.
\end{lemma}

\begin{proof}
	Let $\mathfrak b$ be such a subalgebra. Since
	$F_i(\mathfrak p)\subseteq\mathfrak d$ and
	$F_i(\mathfrak d)=0$, we have $F_i^2=0$.
	The induced endomorphism of $\mathfrak p/\mathfrak b$
	is zero, so $F_i(\mathfrak p)\subseteq\mathfrak b$.
	
	In particular, $\mathfrak b$ contains
	\[
	\begin{gathered}
		[E_{21},E_{12}]=E_{22}-E_{11},\qquad
		[E_{21},E_{13}]=E_{23},\\
		[E_{31},E_{12}]=E_{32},\qquad
		[E_{31},E_{13}]=E_{33}-E_{11}.
	\end{gathered}
	\]
	These elements span $\mathfrak d$, hence
	$\mathfrak d\subseteq\mathfrak b$.
	Thus $\mathfrak b\cap E$ is a one-dimensional
	$\mathfrak d$-invariant subspace of $E$.
	The restrictions of $\operatorname{ad}(E_{23})$
	and $\operatorname{ad}(E_{32})$ to $E$ have square
	zero and kernels $\kk E_{13}$ and $\kk E_{12}$,
	respectively. Both must annihilate
	$\mathfrak b\cap E$, which is impossible.
\end{proof}

\begin{proposition}\label{prop:parabolic-not-quotient}
	The Hopf algebra $H_p$ is not a Hopf quotient of an IHOE.
\end{proposition}

\begin{proof}
	Suppose that $\pi:T\twoheadrightarrow H_p$ is a Hopf
	algebra epimorphism, where $T$ is an IHOE with \eqref{eq:ihoe-chain}. Set $B_j=\pi(T_j)$.
	Since $A$ is normal,  $AB_j$ is a Hopf subalgebra.
	Let $C=AB_{j-1}\subsetneq AB_j=H_p$ be the last
	strict inclusion.
	
	By \cite[Proposition~2.2(2)]{BZ}, there is an image
	$x$ of an Ore generator such that
	$\epsilon(x)=0$ and
	$\overline{\Delta}(x)\in B_{j-1}^+\otimes B_{j-1}^+$.
	In particular, $H_p$ is generated by $C$ and $x$.
	The Ore relation gives
	$xB_{j-1}\subseteq B_{j-1}+B_{j-1}x$.
	For $a\in A$, we have
	\[
	xa=\sum\operatorname{ad}_{\ell}(x_{(1)})(a)x_{(2)}\in C+Ax.
	\]
Hence $xC\subseteq C+Cx$.
	
	By Lemma~\ref{lem:parabolic-intermediate},
	$C=A\otimes u(\mathfrak b)$ for a restricted Lie
	subalgebra $\mathfrak b$ of $\mathfrak p$.
	By Proposition~\ref{prop:pbw}(2), there are $c\in u(\mathfrak b)^+$ and
	$y\in\mathfrak p$ such that $q(x)=c+y$. Since
	$\rho(\widetilde y)=\widetilde y\otimes1+1\otimes y$,
	we have
	\[
	\rho(x-\widetilde y)
	=(x-\widetilde y)\otimes1+1\otimes c
	+(\id\otimes q)\overline{\Delta}(x)
	\in H_p\otimes u(\mathfrak b).
	\]
	Thus $x-\widetilde y\in A\otimes u(\mathfrak b)=C$.
	Replacing $x$ by $\widetilde y$, we retain
	$xC\subseteq C+Cx$ and have
	$\overline{\Delta}(x)\in C^+\otimes C^+$.
	Also, $y\notin\mathfrak b$, since $x\notin C$.
	
    Since $q$ is an algebra map, we have
    \[
    y u(\mathfrak b)=q(x)q(C)=q(xC)\subseteq q(C+Cx)=u(\mathfrak b)+u(\mathfrak b)y.
    \]
	For $a\in\mathfrak b$, by Proposition~\ref{prop:pbw}(2),
	\[
	[y,a]\in\mathfrak p\cap\bigl(u(\mathfrak b)+u(\mathfrak b)y\bigr)=\mathfrak b+\kk y.
	\]
    Thus $\mathfrak L=\mathfrak b+\kk y$ is a Lie
	subalgebra of $\mathfrak p$. Since $u(\mathfrak b)$
	and $y$ generate $Q$, the restricted Lie subalgebra
	generated by $\mathfrak L$ is $\mathfrak p$.
	
	From \eqref{eq:parabolic-lift} and
	$\overline{\Delta}(x)\in C^+\otimes C^+$,
	\[
	\sum_{i=1}^2 F_i(y)\otimes t_i=(q\otimes\id)\overline{\Delta}(x)\in u(\mathfrak b)\otimes C.
	\]
	As $t_1,t_2$ are linearly independent and
	$F_i(y)\in\mathfrak p$,
	$F_i(y)\in u(\mathfrak b)\cap\mathfrak p=\mathfrak b$ for $i=1,2$.
	By Lemma~\ref{lem:parabolic-intermediate},
	$F_i(\mathfrak b)\subseteq\mathfrak b$.
	Hence $W+\mathfrak L$ is a Lie subalgebra of
	$\mathfrak{sl}_3$ and the restricted closure is
	$\mathfrak{sl}_3$.
	
	By Lemma~\ref{lem:closure},
	$[\mathfrak{sl}_3,\mathfrak{sl}_3]\subseteq W+\mathfrak L$.
	Since $\mathfrak{sl}_3$ is perfect in every
	characteristic,
	$W+\mathfrak L=\mathfrak{sl}_3$, which implies that $\mathfrak L=\mathfrak p$
	since $\mathfrak{sl}_3=\mathfrak p\oplus W$ and
	$\mathfrak L\subseteq\mathfrak p$.

	Consequently, $\mathfrak b$ is a codimension-one
	Lie subalgebra of $\mathfrak p$ stable under both
	$F_1$ and $F_2$, contrary to
	Lemma~\ref{lem:parabolic-hyperplane}.
\end{proof}

\section*{Acknowledgements}
This work was partially supported by the Fundamental and Interdisciplinary Disciplines Breakthrough
Plan of the Ministry of Education of China (Grant No. JYB2025XDXM112), the National Natural Science Foundation of China (Grant No. 12401041), and the Science and Technology Commission of Shanghai Municipality (Grant No. 22DZ2229014). R. Xiong thanks Professors Hongmei Hu and Guisong Zhou
for reading an earlier draft and making helpful suggestions.

\end{document}